\documentclass[reqno, a4paper]{amsart}
\usepackage{amsfonts, amsmath, amsthm, amssymb, latexsym, xfrac, mathrsfs, mathtools, float, xcolor}

\usepackage{bbm}
\usepackage{tikz}
\usetikzlibrary{math}

\usepackage[
  headheight=14pt,
  top=1.45in,bottom=1.35in,left=1.14in,right=1.58in,
  twoside,
  asymmetric,
]{geometry}
\usepackage{hyperref, xcolor}
\hypersetup{
    colorlinks = false,
    linkbordercolor = {white},
    pdfauthor={Lukas Langen}
}

\usepackage[utf8]{inputenc}

\usepackage{parskip}

\usepackage[font=scriptsize]{caption}
\usepackage{subcaption}

\newcommand\id{\operatorname{id}}

\newcommand\supp{\operatorname{supp}}

\newcommand\Lbrace{\left\{}
\newcommand\Rbrace{\right\}}

\newcommand\wt{\widetilde}
\newcommand\N{\ensuremath{\mathbb{N}}}
\newcommand\R{\ensuremath{\mathbb{R}}}

\newcommand\C{\ensuremath{\mathbb{C}}}

\renewcommand\a{\mathfrak{a}}
\newcommand\h{\mathfrak{h}}

\renewcommand{\Re}{\text{Re}}

\newcommand\weylcham{\ensuremath{\overline{\a_{+}}}}

\newcommand\conv{\operatorname{conv}}

\DeclareMathOperator{\spann}{span}

\makeatother

\usepackage[nameinlink,capitalize]{cleveref}%,german

\makeatletter
\@namedef{subjclassname@2020}{\textup{2020} Mathematics Subject Classification}
\makeatother

\theoremstyle{plain}
\newtheorem{theorem}{Theorem}[section]

\newtheorem{lemma}[theorem]{Lemma}
\newtheorem{proposition}[theorem]{Proposition}
\theoremstyle{definition}

\theoremstyle{remark}
\newtheorem{remark}[theorem]{Remark}

\numberwithin{equation}{section}

\AddToHook{env/theorem/begin}{\crefalias{theorem}{theorem}}
\AddToHook{env/lemma/begin}{\crefalias{theorem}{lemma}}
\AddToHook{env/proposition/begin}{\crefalias{theorem}{proposition}}
\AddToHook{env/corollary/begin}{\crefalias{theorem}{corollary}}
\AddToHook{env/definition/begin}{\crefalias{theorem}{definition}}
\AddToHook{env/remark/begin}{\crefalias{theorem}{remark}}
\AddToHook{env/remarks/begin}{\crefalias{theorem}{remarks}}
\AddToHook{env/example/begin}{\crefalias{theorem}{example}}
\AddToHook{env/examples/begin}{\crefalias{theorem}{examples}}

\let\phi\varphi

\title[Kostant convexity \& HC formula for the Cherednik-Opdam kernel]{Kostant convexity and Harish-Chandra integral formula for the Cherednik-Opdam kernel}
\author{Lukas Langen}
\address{Institut f\"ur Mathematik, Universit\"at Paderborn, Warburger Str. 100, D-33098 Paderborn, Germany}
\email{llangen@math.upb.de}

\newcommand{\fundingThanks}{The author was supported by the German Research Foundation (DFG) via the grant SFB-TRR  358/1 2023-491392403.}

\thanks{\fundingThanks}

\begin{document}

\date{\today}

\begin{abstract}
  We obtain the representing measures for the Cherednik-Opdam kernel as the (unique) fixed point of a certain contraction mapping derived from the differential system the kernel satisfies. This provides an alternative proof of the existence of the measures recently obtained by McSwiggen and Sahi without invoking the $q$-degenerations of the theory. Studying this contraction in detail allows us to determine the support of the measures, which is the full convex hull of the Weyl orbit of the spatial parameter, and even to show that these measures are absolutely continuous with respect to the corresponding Lebesgue measure on the supports. In particular, this gives a new proof of Kostant's convexity theorem for spherical functions on Riemannian symmetric spaces of the non-compact type $G/K$ using only reasoning on the maximal abelian subspace $\a$ without invoking further ambient geometry and structure theory. 
\end{abstract}

\maketitle

\section{Introduction and Preliminaries}
Let $R\subseteq\a^{*}$ be a crystallographic, but not necessarily reduced root system in the dual of a Euclidean space $(\a, \langle \cdot, \cdot\rangle)$ of dimension $n$. Furthermore, we shall extend $\langle \cdot, \cdot\rangle$ in a $\C$-bilinear fashion to the complexification $\h=\C\otimes_{\R}\a$ of $\a$ and also denote the corresponding inner product on $\a^{*}$ by the same symbol. We denote by $|\cdot|$ the norm induced by $\langle \cdot, \cdot\rangle$ on $\a$ and $\a^{*}$.
For $\alpha\in R$ consider the reflection $s_{\alpha}(x)=x-\alpha(x) \alpha^{\vee}$, where $\alpha^{\vee}\in\a$ denotes the coroot of $\alpha$ and is determined by $\lambda(\alpha^{\vee})=2\langle \alpha, \lambda\rangle/\langle \alpha, \alpha\rangle$ for all $\lambda\in\a^{*}$. The finite reflection group $W$ (Weyl group) is generated by the reflections $s_{\alpha}$. We fix a positive subsystem $R_{+}\subseteq R$ and the corresponding Weyl chamber $\weylcham$.
Throughout we further fix a non-negative $W$-invariant function $k\colon R\to [0, \infty)$ called multiplicity function.
We denote by
\begin{align*}
  \rho_{k} = \frac 1 2 \sum_{\alpha\in R_{+}} k_{\alpha}\alpha
\end{align*}
the Weyl vector. 
For $\xi\in\h$ the Cherednik operator $T_{\xi}=T_{\xi}(R_{+}, k)$ is the differential-difference operator on $\h$ defined by
\begin{align}\label{eqn:defCherednik}
  T_{\xi} = \partial_{\xi} - \rho_{k}(\xi) + \sum_{\alpha\in R_{+}}k_{\alpha}\alpha(\xi) \frac{1-s_{\alpha}}{1-e^{-\alpha}},
\end{align}
where for $\lambda\in\h^{*}$ the exponential $e^{\lambda}$ is defined by $e^{\lambda}(z)\coloneqq e^{\lambda(z)}\ (z\in\h)$.
Remarkably, the Cherednik operators commute (\cite{cherednik}) and one is thus led to study their joint eigenproblem. As it turns out, there is a $W$-invariant $0$-neighbourhood $U\subseteq\a$ and a unique holomorphic function
\begin{align*}
  G_{k}\colon \h^{*}\times (\a+iU) \to\C,
\end{align*}
such that
\begin{align}\label{eqn:Geigenvalue}
  \begin{cases}
    T_{\xi}\,G_{k}(\lambda, z)=\lambda(\xi)G_{k}(\lambda, z) &\text{for all}\ \xi\in\h,\\
    G_{k}(\cdot, 0)\equiv 1.
  \end{cases}
\end{align}
This function $G_{k}$ is called the Cherednik-Opdam kernel (\cite{opdam}).
Associated with the weight function
\begin{align*}
  \delta_{k}\coloneqq \prod_{\alpha\in R_{+}} |2\sinh\tfrac{\alpha}{2}|^{2k_{\alpha}} = e^{2\rho_{k}} \prod_{\alpha\in R_{+}}|1-e^{-\alpha}|^{2 k_{\alpha}}
\end{align*}
there is an integral transform with $G_{k}$ as the integral kernel, which has a particularly rich harmonic analysis (\cite{opdam, cherednikTransform, schapira}).
This generalizes the theory of spherical transforms on Riemannian symmetric spaces of the compact and the non-compact type.
In fact, the $W$-invariant analogue of $G_{k}$ is the hypergeometric function
\begin{align*}
  F_{k}(\lambda, \cdot) = \frac{1}{|W|}\sum_{w\in W}G_{k}(\lambda, w^{-1}\cdot).
\end{align*}
For certain values of the multiplicity function $k$ the triple $(\a, R, k)$ arises naturally from a Riemannian symmetric space of non-compact type $G/K$ and its Cartan decomposition $G=K(\exp\a)K$, see \cite{ho1, hs}. In this case, the spherical functions $\phi_{\lambda}$ on $G/K$, which are completely determined by their restriction to $\exp\a$, satisfy
\begin{align*}
  \phi_{\lambda}(\exp H) = F_{k}(\lambda, H) \qquad (\forall H\in\a). 
\end{align*}
Thus, $F_{k}$ and $G_{k}$ share many properties with spherical functions. However, proving such properties often requires completely different methods from those in the group cases, since for general $k$ we lose the Lie groups $G$ and $K$ and their accompanying structure theory. What makes many problems tractable, and the present paper will be another example of that, is that the non-symmetric counterpart $G_{k}$ of $F_{k}$ satisfies a much simpler eigenproblem (\ref{eqn:Geigenvalue}) and the Cherednik operators have the nice explicit form (\ref{eqn:defCherednik}).

It was conjectured for a long time, and recently proven by McSwiggen and Sahi (\cite{mcswiggenSahi}), that the Cherednik-Opdam kernel has an integral representation
\begin{align}\label{eqn:intRep}
  G_{k}(\lambda, x) = \int_{\a} e ^{(\lambda+\rho_{k})(\xi)}\ d\pi_{k, x}(\xi) 
\end{align}
with a compactly supported probability measure $\pi_{k, x}$, generalizing Harish-Chandra's integral formula for spherical functions on symmetric spaces \cite{hcRepII, hcSPh1}.
The authors of \cite{mcswiggenSahi} proved the existence of such a measure by exploiting a limit of (non-symmetric) Macdonald polynomials to the Cherednik-Opdam kernel and non-trivial positivity and duality results for the Macdonald polynomials (\cite{ramYip, sahi}). A similar approach, contracting from the Heckman-Opdam polynomials to the Dunkl kernel, was already used by Rösler and Voit (\cite{roslerVoit}) to obtain an analogous representing measure for the Dunkl kernel.

In this paper, we obtain the representing measures $\pi_{k, x}$ in (\ref{eqn:intRep}) by a completely different method, avoiding having to pass to the Macdonald theory sitting above and then going back via a limiting procedure. Instead, we obtain from the eigenvalue equation (\ref{eqn:Geigenvalue}) an integral equation the Cherednik-Opdam kernel satisfies. We exploit this to construct a contraction mapping $Q$ on a suitable complete metric space of which the family of representing measures $(\pi_{k, x})_{x}$ will be the unique fixed point. The upshot will be twofold:

On the one hand, the explicit form of this contraction $Q$ allows us to precisely determine the support of the measures $\pi_{k, x}$. While it is clear from the construction in \cite{mcswiggenSahi}, or alternatively by Fourier theory and known estimates on $G_{k}$ (\cite{opdam, schapira, trimeche}), that the measures $\pi_{k, x}$ have to satisfy
\begin{align*}
  \supp\pi_{k, x}\subseteq \conv(W.x), 
\end{align*}
we prove that actually
\begin{align*}
  \supp \pi_{k, x}=\conv(W.x)\quad\text{if}\ k>0.
\end{align*}
Thus, we obtain a generalization of the classical Kostant convexity theorem (\cite{kostant}).  Furthermore, this also provides a proof of the classical Kostant convexity theorem for spherical functions which remarkably uses no further structure theory and works intrinsically on the maximal abelian subspace $\a$ of $G/K$.

On the other hand, we are able to prove that for $k>0$, the measure $\pi_{k, x}$ is absolutely continuous with respect to the Lebesgue measure on $\spann(W.x)$. For the $W$-mean $\wt\pi_{k, x}=|W|^{-1}\sum_{w\in W}\pi_{k, wx}$  this result is known in the geometric cases as this measure is the push-forward of the Haar measure on the Lie group $K$ to the maximal abelian $\a$ by a submersion outside a null set (\cite{fjR,helgasonGroups}). For general multiplicity $k>0$ and the non-symmetric measures $\pi_{k, x}$, absolute continuity is highly non-obvious.

In fact, analogous results for representing measures for the Dunkl kernel were long-standing conjectures and are treated in a forthcoming manuscript (\cite{lor}).
The method we use here is analogous to the approach in \cite{lor}, but due to the lack of self-duality of the trigonometric setting compared to rational Dunkl theory, the present situation is actually more complicated.
We are thus forced to consider a mapping on families of measures instead of just one operator on the space of measures, as in \cite{lor}.

\section{A contraction mapping}
Using the explicit form of the Cherednik operators and the eigenvalue property of the Cherednik-Opdam kernel, we now construct a contraction mapping on a suitable complete metric space which has the collection of representing measures (\ref{eqn:intRep}) as its unique fixed point. We shall throughout assume that 
\begin{align*}
   \gamma \coloneqq \sum_{\alpha\in R_{+}}k_{\alpha}> 0.
\end{align*}

\begin{lemma}\label{lem:integralEquationG}
  For all $z\in\a$ and $\lambda\in\h^{*}$ the Cherednik-Opdam kernel satisfies the identity
  \begin{align}\label{eqn:intEqGk}
    G_{k}(\lambda, z) = \sum_{\alpha\in R_{+}}k_{\alpha}\int_{0}^{1} p_{\alpha}(t, z)e^{(1-t)(\lambda+\rho_{k})(z)}G_{k}(\lambda, ts_{\alpha}z)\ dt,
  \end{align}
  where
  \begin{align*}
    p_{\alpha}(t, z)=e^{-(1-t)\rho_{k}(z)}\delta_{k}^{1/2}(tz)\delta_{k}^{-1/2}(z)\frac{\alpha(z)}{1-e^{-\alpha(tz)}}.
  \end{align*}
  In particular, since $G_{k}(-\rho_{k}, \cdot)\equiv 1$,
  \begin{align}\label{eqn:mass1}
    \sum_{\alpha\in R_{+}} k_{\alpha}\int_{0}^{1} p_{\alpha}(t, z)\ dt=1.
  \end{align}
\end{lemma}
\begin{remark}
The function $p_{\alpha}(t, z)$ extends continuously to all $(t, z)\in (0, 1]\times \a$, which we implicitly assume when $z\in\a$ is not regular. Indeed, note that we can write
\begin{align}\label{eqn:contPalpha}
  p_{\alpha}(t, z) = e^{-(1-t)\rho_{k}(z)+t\alpha(z)/2}h_{\alpha}(tz)^{-1}t^{\gamma-1}\prod_{\beta\in R_{+}}\big(h_{\beta}(tz)h_{\beta}(z)^{-1}\big)^{k_{\beta}}
\end{align}
with 
\begin{align*}
  h_{\beta}(y)=\frac{\sinh(\beta(y)/2)}{\beta(y)/2}. 
\end{align*}
In particular, for every compact $K\subseteq\a$ there are constants $c_{K},C_{K}>0$ such that 
\begin{align}\label{ineq:growthPalpha}
  c_{K}t^{\gamma-1}\leq p_{\alpha}(t, z)\leq C_{K}t^{\gamma-1} \quad\text{for all}\ (t, z)\in (0, 1]\times K.
\end{align}
\end{remark}
\begin{proof}
  Let $\xi\in\a$ be regular. Then
  \begin{align*}
    \partial_{\xi} \delta_{k}^{1/2} &= \delta_{k}^{1/2} \sum_{\alpha\in R_{+}}k_{\alpha}\alpha(\xi) \tfrac 1 2 \coth\tfrac\alpha 2\\
                                       &= \delta_{k}^{1/2}\left(-\rho_{k}(\xi)+\sum_{\alpha\in R_{+}}k_{\alpha}\alpha(\xi)\frac{1}{1-e^{-\alpha}}\right).
  \end{align*}
  Furthermore,
  \begin{align*}
    \partial_{\xi} G_{k}(\lambda, \cdot) = (\lambda+\rho_{k})(\xi)G_{k}(\lambda, \cdot) - \sum_{\alpha\in R_{+}} k_{\alpha}\alpha(\xi) \frac{1}{1-e^{-\alpha}}(G_{k}(\lambda, \cdot)-G_{k}(\lambda, s_{\alpha}\cdot)). 
  \end{align*}
   If we define
  \begin{align*}
    F(t) \coloneqq e^{-t\lambda(\xi)}\delta_{k}^{1/2}(t\xi) G_{k}(\lambda, t\xi)
  \end{align*}
  then direct calculation similar to what was done in \cite{roslerDeJeu, langen, lor} yields
  \begin{align*}
    F'(t) = \sum_{\alpha\in R_{+}} k_{\alpha}\alpha(\xi)\frac{1}{1-e^{-t\alpha(\xi)}}e^{-t\lambda(\xi)}\delta_{k}^{1/2}(t\xi)G_{k}(\lambda, ts_{\alpha}\xi).
  \end{align*}
  Now $F(0)=0$ and thus integrating gives
  \begin{align*}
    F(1)=\sum_{\alpha\in R_{+}}k_{\alpha}\alpha(\xi)\int_{0}^{1} e^{-t\lambda(\xi)}\frac{1}{1-e^{-t\alpha(\xi)}}\delta_{k}^{1/2}(t\xi)G_{k}(\lambda, ts_{\alpha}\xi)\ dt.
  \end{align*}
  Since $$F(1)=e^{-\lambda(\xi)}\delta_{k}^{1/2}(\xi)G_{k}(\lambda, \xi)$$ the claim follows with $\xi=z\in\a$ regular. Using \cref{ineq:growthPalpha} we see that for $z$ in a compact set $K$, $p_{\alpha}(t, z)$ is bounded by $C_{K}t^{\gamma-1}$ which is integrable. Thus the identity extends to all $z\in\a$ by continuity of parameter integrals. From the eigenvalue property \cref{eqn:Geigenvalue} and the explicit form of the Cherednik operators, we immediately see $G_{k}(-\rho_{k}, \cdot)\equiv 1$.
\end{proof}

Suppose now for a moment that the Cherednik-Opdam kernel has the desired representing measure, that is
\begin{align*}
  G_{k}(\lambda, z) = \int_{\a} e^{(\lambda+\rho_{k})(\xi)}\ d\pi_{z}(\xi). 
\end{align*}
Then inserting this into \cref{eqn:intEqGk} gives
\begin{align*}
  \int_{\a}e^{(\lambda+\rho_{k})(\xi)}\ d\pi_{z}(\xi) &= \sum_{\alpha\in R_{+}} k_{\alpha}\int_{0}^{1}p_{\alpha}(t, z)e^{(1-t)(\lambda+\rho_{k})(z)}\int_{\a}e^{(\lambda+\rho_{k})(\xi)}\ d\pi_{ts_{\alpha}z}(\xi)\ dt\\
                                                      &=\sum_{\alpha\in R_{+}}k_{\alpha}\int_{0}^{1}p_{\alpha}(t, z)\int_{\a}e^{(\lambda+\rho_{k})(\xi+(1-t)z)}\ d\pi_{ts_{\alpha}z}(\xi)\ dt.
\end{align*}
Heuristically, uniqueness of the Fourier transform thus implies
\begin{align}\label{eqn:fixedPointRepMeasures}
  \pi_{z} = \sum_{\alpha\in R_{+}}k_{\alpha}\int_{0}^{1}p_{\alpha}(t, z)(\tau_{(1-t)z})_{*}(\pi_{ts_{\alpha}z})\ dt, 
\end{align}
where $\tau_{\eta}\colon\a\to\a, y\mapsto y+\eta$ denotes translation and $(\tau_{\eta})_{*}(\mu)$ the push-forward of a measure $\mu$.
We are thus led to study the mapping $Q$ defined on a family $(\mu_{z})_{z\in\a}$ of measures by
\begin{align}\label{eqn:defQPointwise}
  (Q\mu)_{z}\coloneqq \sum_{\alpha\in R_{+}}k_{\alpha}\int_{0}^{1}p_{\alpha}(t, z)(\tau_{(1-t)z})_{*}(\mu_{ts_{\alpha}z})\ dt. 
\end{align}
Certainly several things have to be checked in order for this formal definition to become meaningful, which will be done shortly.
Note that by \cref{eqn:fixedPointRepMeasures} the representing measures would in a suitable sense be a fixed family of the mapping $Q$.

We will now show that $Q\colon X\to X$ is a contraction on a suitable complete metric space $X$. Thus, by the Banach fixed-point theorem there is a unique $\mu=(\mu_{z})_{z}\in X$ such that $Q\mu = \mu$. The $\mu_{z}$ will (by definition of $X$) be probability measures, and thus we will see that the representing measure $\pi_{z}$ of $G_{k}(\lambda, z)$ exists.

We abbreviate $C(y)\coloneqq \conv(W.y)$. Throughout this section, we fix $x\in\a$ and let $K=C(x)$. We define
\begin{align*}
  X \coloneqq \{\mu = (\mu_{z})_{z\in K}\in C(K, M^{1}(K)) : \supp\mu_{z}\subseteq C(z)\}.
\end{align*}
Here, $M^{1}(K)$ denotes the space of probability measures on $K=C(x)$ endowed with the $1$-Wasserstein (Kantorovich-Rubinstein) metric
\begin{align*}
  d_{W}(\mu,\nu)\coloneqq\sup\Lbrace \int_{K}f\ d(\mu-\nu)\ \big\vert\ f\colon K\to\R,\ \operatorname{Lip}(f)\leq 1\Rbrace,\qquad (\forall\mu,\nu\in M^{1}(K))
\end{align*}
which induces the topology of weak convergence of probability measures with support in the compact set $K\subseteq\a$, as those all have finite moments (\cite[Rem. 6.5 \& Cor. 6.13]{villani}). 
\begin{remark}\label{rem:lipExt}
  Note that we can always extend a Lipschitz continuous function $f\colon K\to\R$ to a Lipschitz continuous function $f\colon\a\to\R$ without increasing the Lipschitz constant by McShane's lemma. Thus we can also take the supremum over all $f\colon\a\to\R$ with $\operatorname{Lip}(f)\leq 1$ in the definition of $d_{W}$, which will become useful later.
\end{remark}
We then endow $X$ with the metric
\begin{align}\label{eqn:defMetric}
  d(\mu, \nu) \coloneqq \sup_{z\in K\setminus\{0\}} \frac{1}{|z|}d_{W}(\mu_{z}, \nu_{z}). 
\end{align}
Note that this is indeed a metric: the support condition always forces $\mu_{0}=\delta_{0}$ for $\mu\in X$, thus $d$ is definite. The further properties are immediate, since $d_{W}$ is a metric.
The metric $d$ differs from the usual uniform metric $d_{u}$ on $C(K\setminus\{0\}, M^{1}(K))$ exactly by the scaling factor $|z|^{-1}$, which will turn out to be crucial to make $Q$ a contraction, since otherwise it would only be $1$-Lipschitz.
We note at this point that $M^{1}(K)$ is complete, since $K\subseteq\a$ is compact (\cite[Ch. 2.6]{parthasarathy}). Furthermore, we have
\begin{lemma}\label{lem:borelMeasurable}
  Let $A\subseteq K$ be measurable and $\mu=(\mu_{z})_{z\in K}\in C(K, M^{1}(K))$. Then the function
  \begin{align*}
  f_{\mu, A}\colon K\to\C,\ z\mapsto \mu_{z}(A) 
  \end{align*}
  is measurable.
\end{lemma}
\begin{proof}
  If $U\subseteq K$ is open, there are $f_{n}\in C(K)$ with $0\leq f_{n}\uparrow \mathbbm{1}_{U}$. Thus $f_{\mu, U}$ is measurable as the pointwise limit of the measurable functions $g_{n}(z)=\mu_{z}(f_{n})$. Thus the set $\mathcal D$ of all measurable $A\subseteq K$ for which $f_{\mu, A}$ is measurable contains all open $U\subseteq K$. But one easily verifies that $\mathcal D$ is a Dynkin system. Thus $\mathcal D$ contains a family of generators of the Borel $\sigma$-algebra $\mathcal B(K)$ on $K$ which is stable under finite intersections. Thus $\mathcal D=\mathcal B(K)$.
\end{proof}

\begin{lemma}
  The metric space $(X, d)$ is complete. 
\end{lemma}
\begin{proof}
  Let $(\mu^{(n)})_{n\in\N}\subseteq X$ be a Cauchy sequence in $(X, d)$. Since
  \begin{align*}
    d_{W}(\mu_{z}, \nu_{z}) \leq |x|d(\mu, \nu) \qquad (\forall z\in K, \forall \mu, \nu\in X),
  \end{align*}
  by taking the supremum we see that $(\mu ^{(n)})_{n\in\N}$ is also a Cauchy sequence in $Y=C(K, M^{1}(K))$ with respect to the uniform metric
  \begin{align*}
    d_{u}(f, g) \coloneqq \sup_{z\in K} d_{W}(f(z), g(z)). 
  \end{align*}
  Since $M^{1}(K)$ is complete, $(Y, d_{u})$ is complete and thus there exists a $\mu\in Y$ such that $\mu^{(n)}\to \mu$ in $(Y, d_{u})$. Since for $z\in K$ we have $\supp \mu^{(n)}_{z}\subseteq C(z)$, we must have $\supp \mu_{z}\subseteq C(z)$. Thus $\mu\in X$. Now
  \begin{align*}
    d_{W}(\mu^{(n)}_{z}, \mu_{z})\leq \sup_{m\geq n} d_{W}(\mu^{(n)}_{z}, \mu^{(m)}_{z}) 
  \end{align*}
  thus
  \begin{align*}
    d(\mu^{(n)}, \mu) \leq \sup_{z\in K\setminus\{0\}}\sup_{m\geq n}\frac{1}{|z|}d_{W}(\mu^{(n)}_{z}, \mu^{(m)}_{z}) \leq \sup_{m\geq n} d(\mu^{(n)}, \mu^{(m)}),
  \end{align*}
  so with $n\to\infty$ we see that indeed $\mu^{(n)}\to\mu$ in $(X, d)$.
\end{proof}

\begin{lemma}
  For $\mu\in X$ and $z\in K$, the expression $(Q\mu)_{z}$ in \cref{eqn:defQPointwise} is a well-defined probability measure on $K$.
  The assignment $X\ni \mu \mapsto ((Q\mu)_{z})_{z\in K}$ defines a map $Q\colon X\to X$. 
\end{lemma}
\begin{proof}
  Let $\mu\in X$ and $f\in C(K)$. Then the map
  \begin{align*}
    z\mapsto \mu_{z}(f) 
  \end{align*}
  is continuous and thus measurable, as we endowed $M^{1}(K)$ with the topology of weak convergence of measures.
  By \cref{ineq:growthPalpha},
  \begin{align*}
  (Q\mu)_{z}(f)=\sum_{\alpha\in R_{+}}k_{\alpha}\int_{0}^{1}p_{\alpha}(t, z)\mu_{ts_{\alpha}z}(f\circ\tau_{(1-t)z})\ dt
  \end{align*}
  maps $f\geq 0$ to $(Q\mu)_{z}(f)\geq 0$ and we have
  \begin{align*}
    |(Q\mu)_{z}(f)| \leq \sum_{\alpha\in R_{+}}k_{\alpha}\int_{0}^{1}p_{\alpha}(t, z)\ dt\ \|f\|_{\infty}. 
  \end{align*}
  Furthermore, by \cref{eqn:mass1},
  \begin{align*}
    (Q\mu)_{z}(1) = \sum_{\alpha\in R_{+}}k_{\alpha}\int_{0}^{1}p_{\alpha}(t, z)\ dt = 1. 
  \end{align*}
  Thus $(Q\mu)_{z}$ is a probability measure on $K$ by the Riesz representation theorem.
  Since
  \begin{align*}
    \supp (\tau_{(1-t)z})_{*}(\mu_{ts_{\alpha}z}) &= (1-t)z+\supp\mu_{ts_{\alpha}z}\\
                                                  &\subseteq (1-t)z+C(ts_{\alpha}z)\\
                                                  &= (1-t)z+C(tz)\subseteq C(z),
  \end{align*}
  we see $\supp (Q\mu)_{z}\subseteq C(z)$.
Finally, the assignment $z\mapsto (Q\mu)_{z}$ is continuous as we see that $(Q\mu)_{z}(f)$ with fixed $f\in C(K)$ is a continuous parameter integral with parameter $z\in K$ using \cref{ineq:growthPalpha}. Note that in order to see continuity of $z\mapsto (\tau_{(1-t)z})_{*}(\mu_{ts_{\alpha}z})$ we used the simple fact that if measures $\nu_{n}\to\nu$ weakly and continuous functions $f_{n}\to f$ uniformly, then $\nu_{n}(f_{n})\to\nu(f)$.
\end{proof}

\begin{proposition}\label{prop:contraction}
  The mapping $Q\colon X\to X$ is a contraction. 
\end{proposition}
\begin{proof}
  First note that for measures $\mu, \nu\in M^{1}(\a)$ we have
  \begin{align*}
    d_{W}((\tau_{y})_{*}(\mu), (\tau_{y})_{*}(\nu)) = d_{W}(\mu, \nu)
  \end{align*}
  for $y\in\a$. Now let $\mu,\nu\in X$. Using this translation invariance of the Wasserstein metric, we thus see
  \begin{align*}
    &d_{W}((Q\mu)_{z}, (Q\nu)_{z})=\sup_{f} \Big((Q\mu)_{z}(f)-(Q\nu)_{z}(f) \Big)\\
    \leq\ &\sum_{\alpha\in R_{+}}k_{\alpha}\int_{0}^{1} p_{\alpha}(t, z)  \sup_{f} \big(\mu_{ts_{\alpha}z}(f)-\nu_{ts_{\alpha}z}(f)\big) dt,
  \end{align*}
  where we take the supremum over all $f\colon \a\to \R$ with $\operatorname{Lip}(f)\leq 1$, see \cref{rem:lipExt}.
  But now by definition of the metric $d$, we see
  \begin{align*}
  \sup_{f}\big(\mu_{ts_{\alpha}z}(f) - \nu_{ts_{\alpha}z}(f)\big) = d_{W}(\mu_{ts_{\alpha}z}, \nu_{ts_{\alpha}z})\leq |ts_{\alpha}z| d(\mu,\nu).
  \end{align*}
  Hence
  \begin{align*}
  \frac{1}{|z|}d_{W}((Q\mu)_{z}, (Q\nu)_{z}) &\leq c(z) d(\mu, \nu) 
  \end{align*}
  with
  \begin{align}\label{eqn:contractionConstantC}
    c(z)&=\sum_{\alpha\in R_{+}}k_{\alpha}\int_{0}^{1} p_{\alpha}(t, z)t\ dt.
  \end{align}
  Now we already know from \cref{eqn:mass1} that $g(t, z)=\sum_{\alpha\in R_{+}}k_{\alpha}p_{\alpha}(t, z)$ is continuous on $(0, 1]\times\a$, positive, and $\int_{0}^{1}g(t, z)\, dt =1$ for all $z\in\a$. Thus $c(z)<1$ and $c(z)$ is continuous in $z$ as a parameter integral, see \cref{ineq:growthPalpha}. In particular, $C\coloneqq \max_{z\in K}c(z)< 1$ and $\operatorname{Lip}(Q)\leq C < 1$.
\end{proof}

To finally see that the unique fixed point of $Q$ is actually the family of representing measures for $G_{k}$, we will need the following uniqueness result for the integral equation \cref{eqn:intEqGk}.
\begin{lemma}\label{lem:uniqueSolIntEq}
  Let $\lambda\in\h^{*}$. Let $g\colon K\to \C$ be continuous with $g(0)=0$ and satisfy
  \begin{align*}
    g(z) = \sum_{\alpha\in R_{+}}k_{\alpha}\int_{0}^{1} p_{\alpha}(t, z)e^{(1-t)(\lambda+\rho_{k})(z)}g(ts_{\alpha}z)\ dt. 
  \end{align*}
  Then $g\equiv 0$.
\end{lemma}
\begin{proof}
  Consider $u(z)\coloneqq |g(z)|e^{-|\Re\lambda+\rho_{k}||z|}$. Then
  \begin{align*}
    u(z) \leq \sum_{\alpha\in R_{+}}k_{\alpha}\int_{0}^{1} p_{\alpha}(t, z) u(ts_{\alpha}z)\ dt.
  \end{align*}
  Suppose $M=\max_{z\in K} u(z) >0$ is attained at $z_{0}$. Then $z_{0}\neq 0$ as $g(0)=0$ and furthermore
  \begin{align*}
    0=M-u(z_{0})\geq \sum_{\alpha\in R_{+}}k_{\alpha}\int_{0}^{1}p_{\alpha}(t, z_{0})(M-u(ts_{\alpha}z_{0}))\ dt \geq 0. 
  \end{align*}
  Since $p_{\alpha}(t, z_{0})>0$ for $t\in (0, 1]$, this shows $u(ts_{\alpha}z_{0})=M>0$ for all $t\in (0, 1]$. As $t\to 0$ we reach a contradiction since $u(0)=0$. Thus $g\equiv 0$.
\end{proof}

As a consequence we obtain a different proof of the following result by McSwiggen and Sahi \cite{mcswiggenSahi}:
\begin{theorem}\label{thm:existence}
  For every $x\in\a$ and multiplicity $k\colon R\to [0,\infty)$ there exists a unique probability measure $\pi_{k,x}\in M^{1}(\a)$ such that
  \begin{align*}
    G_{k}(\lambda, x) = \int_{\a}e^{(\lambda+\rho_{k})(\xi)}\ d\pi_{k, x}(\xi) 
  \end{align*}
  for all $\lambda\in\h^{*}$. Furthermore, $\supp \pi_{k,x}\subseteq \conv(W.x)$ and $x\mapsto \pi_{k, x}$ is weakly continuous.
\end{theorem}
\begin{proof}
  The case $k=0$ is trivial as $\pi_{0, x}=\delta_{x}$. Thus we may assume $\gamma>0$.
  Denote by $\pi_{k}=(\pi_{k, z})_{z\in K}$ the unique fixed point of $Q$. Evaluating the equation
  \begin{align*}
    \pi_{k, x} = (Q\pi_{k})_{x}=\sum_{\alpha\in R_{+}}k_{\alpha}\int_{0}^{1} p_{\alpha}(t, x)(\tau_{(1-t)x})_{*}(\pi_{k, ts_{\alpha}x})\ dt
  \end{align*}
  at the function $e^{\lambda+\rho_{k}}|_{K}\in C(K)$ shows that the holomorphic functions
  \begin{align*}
    \h^{*}\ni\lambda\mapsto H_{k}(\lambda, z) \coloneqq\pi_{k, z}(e^{\lambda+\rho_{k}}) 
  \end{align*}
  also satisfy \cref{eqn:intEqGk}. Note that $K\ni z\mapsto H_{k}(\lambda, z)$ is continuous as $e^{\lambda+\rho_{k}}|_{K}\in C(K)$ and $\supp\pi_{k, z}\subseteq C(z)\subseteq K$.
  Furthermore, $H_{k}(\lambda, 0)=1$ since $\pi_{k, 0}=\delta_{0}$.
  Hence the function $g(z)\coloneqq G_{k}(\lambda, z)-H_{k}(\lambda, z)$ satisfies the conditions of \cref{lem:uniqueSolIntEq}, and thus $H_{k}=G_{k}$. But the function $H_{k}$ is precisely the desired integral representation. Note that $H_{k}(\cdot, x)$ already uniquely determines the measure $\pi_{k, x}$ by injectivity of the Fourier-Stieltjes transform.

\end{proof}
\begin{remark}
  Note that we needed no prior knowledge of the support of the representing measures $\pi_{k, x}$ in order to proof of their existence. Instead, the inclusion $\supp\pi_{k, x}\subseteq \conv(W.x)$ is immediately guaranteed by our construction of the metric space $X$.
  In particular, we did not need to know that $G_{k}$ is the Fourier transform of a distribution supported in $C(x)$, which requires non-trivial estimates on $G_{k}$, see \cite{opdam, schapira, trimeche}. Instead, one has now a different method to obtain some rough estimates on $G_{k}$ and its derivatives in the $\lambda$-variable by differentiating the integral representation. 
\end{remark}

\section{Kostant's convexity theorem}
We now use the explicit form of the mapping $Q$ and the fact that the family of representing measures $\pi_{k,x}$ is fixed by $Q$ to prove
\begin{theorem}\label{thm:kostant}
  For all $x\in\a$ and $k> 0$  we have 
  \begin{align*}
     \supp\pi_{k, x}=\conv(W.x).
  \end{align*}
\end{theorem}

Throughout this section, fix $x\in \a$ and $k>0$. Let $K=C(x)$ and construct $(X, d)$ accordingly. 

\begin{lemma}\label{lem:suppQz}
  Let $\mu\in X$. Then
  \begin{align*}
    \supp\, (Q\mu)_{z} = \overline{\bigcup_{\alpha\in R_{+}}\bigcup_{t\in (0, 1)} (1-t)z+\supp (\mu_{ts_{\alpha}z})}
  \end{align*}
  for all $z\in K$.
\end{lemma}
\begin{proof}
  Denote the set on the right side of the equation by $A$.
  Since the case $z=0$ is immediate, we may assume $z\neq 0$. Let $\alpha\in R_{+}$, $t\in (0,1)$ and $\varepsilon >0$. Take an arbitrary $\xi \in \supp \mu_{ts_{\alpha}z}$ and consider $y=(1-t)z+\xi$. Let $B=(1-t)z+B_{\varepsilon}(\xi)$ be a $y$-neighbourhood.
  By the Portmanteau theorem
  \begin{align*}
    \liminf_{r\to t}\ (\tau_{(1-r)z})_{*}(\mu_{rs_{\alpha}z})(B) \geq (\tau_{(1-t)z})_{*}(\mu_{ts_{\alpha}z})(B)
  \end{align*}
  and thus 
  \begin{align*}
     (\tau_{(1-r)z})_{*}(\mu_{rs_{\alpha}z})(B)\geq \tfrac 1 2 \mu_{ts_{\alpha}z}(B_{\varepsilon}(\xi))>0
  \end{align*}
  for $r$ in a $t$-neighbourhood.
  For the fixed measurable set $B$, the map
  \begin{align*}
    r\mapsto (\tau_{(1-r)z})_{*}(\mu_{rs_{\alpha}z})(B)
  \end{align*}
  is measurable.
  Thus
  \begin{align*}
  \int_{0}^{1}p_{\alpha}(r, z)(\tau_{(1-r)z})_{*}(\mu_{rs_{\alpha}z})(B)\ dr > 0 
  \end{align*}
  and $y\in\supp (Q\mu)_{z}$. This shows the inclusion $A\subseteq \supp (Q\mu)_{z}$. On the other hand,
  \begin{align*}
    (\tau_{(1-t)z})_{*}(\mu_{ts_{\alpha}z})(K\setminus A) = 0 
  \end{align*}
  for all $t\in (0, 1)$ and $\alpha\in R_{+}$, so $\supp (Q\mu)_{z}\subseteq A$.
\end{proof}

\begin{proof}[Proof of \cref{thm:kostant}]
  Let $K=C(x)$ and construct $(X, d)$ accordingly.
  Denote by $\pi\in X$ the unique fixed point of $Q\colon X\to X$, thus $\pi_{z}=\pi_{k, z}$ for $z\in K$. We abbreviate $S_{z}\coloneqq \supp\pi_{z}$. By definition of $X$ we know $S_{z}\subseteq C(z)$.
  Using \cref{lem:suppQz} we see
  \begin{align*}
    S_{z} = \overline{\bigcup_{\alpha\in R_{+}}\bigcup_{t\in (0, 1)}(1-t)z+S_{ts_{\alpha}z}}. 
  \end{align*}
  We first claim $z\in S_{z}$ for all $z\in K$. Let $(t_{n})_{n\in \N}\subseteq (0, 1)$ such that $t_{n}\to 0$. Choose arbitrary $\xi_{n}\in S_{t_{n}s_{\alpha}z}$. Then $\xi_{n}\to 0$ as $n\to\infty$ since $S_{tz}\subseteq C(tz)$ and $\bigcap_{t\in (0, 1)}C(tz)=\{0\}$ is an intersection of nested sets. Thus 
  \begin{align*}
    z = \lim_{n\to\infty} (1-t_{n})z+\xi_{n} \in S_{z}.
  \end{align*}
  But now taking $(t_{n})_{n\in\N}\subseteq (0, 1)$ with $t_{n}\to 1$ shows
  \begin{align*}
    s_{\alpha}z = \lim_{n\to \infty} (1-t_{n})z + t_{n}s_{\alpha}z \in S_{z}.
  \end{align*}
  Similarly, $ts_{\beta}s_{\alpha}z\in S_{ts_{\alpha}z}$ then shows $s_{\beta}s_{\alpha}z\in S_{z}$ and thus, continuing in this fashion, the whole Weyl orbit $W.z\subseteq S_{z}$.
  But then
  \begin{align*}
    [z, wz]=\{(1-t)z+twz : t\in [0, 1]\} \subseteq S_{z} 
  \end{align*}
  for all $w\in W$. Proceeding in this fashion, we now see
  \begin{align*}
    (1-t)z + t[s_{\alpha}z, ws_{\alpha}z]\subseteq S_{z}\qquad (\forall t\in [0, 1]),
  \end{align*}
  thus $\conv(\{z, s_{\alpha}z, ws_{\alpha}z\})\subseteq S_{z}$ for all $w\in W$. Inductively, we build up all of $\conv(W.z)$. Consequently, $C(z)=\conv(W.z)\subseteq S_{z}$.
\end{proof}

\section{Absolute continuity of the representing measures}

We now prove that for $k>0$ the representing measure $\pi_{k, x}$ of $G_{k}(\cdot, x)$ is absolutely continuous with respect to the Lebesgue measure $\lambda_{A_{x}}$ on the subspace $A_{x}=\spann(W.x)\supseteq C(x)$.

The proof will go as follows: We consider the operator $Q$ on a certain larger space $\wt X$ of families of measures containing $X$. While we lose the contraction property, the family $\pi_{k}=(\pi_{k, z})_{z\in K}$ will still be a fixed point of $Q\colon\wt X\to\wt X$. We note that $Q$ preserves absolute continuity and furthermore $Q$ is smoothing in the sense that there is a part in $Q^{m}$ (for $m$ sufficiently large) which turns arbitrary measures into absolutely continuous measures. Together with the fixed-point property, we will then be able to see that $\pi_{k, x}$ has no singular part.

We define
\begin{align*}
  \wt X \coloneqq \{\mu=(\mu_{z})_{z\in K} \in \mathcal L^{0}(K, M^{+}_{b}(K)) : \supp \mu_{z}\subseteq C(z),\, \sup_{z\in K}\mu_{z}(K)<\infty\}. 
\end{align*}
Here, $M_{b}^{+}(K)$ denotes the space of bounded positive Borel measures endowed with the topology of weak convergence of measures and $\mathcal L^{0}(K, M_{b}^{+}(K))$ the space of weakly measurable functions $K\to M_{b}^{+}(K)$. While we lose the metric structure on $\wt X$, we still have $X\subseteq\wt X$ and a well-defined map $Q\colon\wt X\to \wt X$ as the following lemma shows.

\begin{lemma}
   The assignment
\begin{align*}
  (Q\mu)_{z}(B)\coloneqq \sum_{\alpha\in R_{+}} k_{\alpha}\int_{0}^{1} p_{\alpha}(t, z) (\tau_{(1-t)z})_{*}(\mu_{ts_{\alpha}z})(B)\ dt 
\end{align*}
for $B\subseteq K$ measurable defines a mapping $Q\colon\wt X\to \wt X$.
\end{lemma}
\begin{proof}
Since $z\mapsto\mu_{z}$ defines a kernel in the sense of \cite[p. 29]{kallenberg}, we see by \cite[Lem. 1.15]{kallenberg} that $(t, z)\mapsto (\tau_{(1-t)z})_{*}(\mu_{ts_{\alpha}z})$ is a kernel. Thus $z\mapsto (Q\mu)_{z}$ is measurable and by \cref{eqn:mass1} we see that indeed $\sup_{z\in K}(Q\mu)_{z}(K)<\infty$.
\end{proof}

\begin{lemma}\label{lem:preservingAbsCont}
  Let $\mu\in \wt X$. If $\mu_{t s_{\alpha}z}\ll \lambda_{A_{ts_{\alpha}z}}$ for all $\alpha\in R_{+}$ and almost all $t\in (0, 1)$, then
  \begin{align*}
    (Q\mu)_{z}\ll \lambda_{A_{z}}. 
  \end{align*}
\end{lemma}
\begin{proof}
  First note that $A_{ts_{\alpha}z}=A_{z}$ for all $\alpha\in R_{+}, t\in (0, 1)$, since $A_{z}=\spann(C(z))$. Let $B\subseteq A_{z}$ be measurable such that $\lambda_{A_{z}}(B)=0$. By translation invariance of the Lebesgue measure we see
  \begin{align*}
    (\tau_{(1-t)z})_{*}(\mu_{ts_{\alpha}z})(B) = 0
  \end{align*}
  so
  \begin{align*}
    (Q\mu)_{z}(B) = 0.
  \end{align*}
\end{proof}

For $\mu\in \wt X$ and $\alpha\in R_{+}$ we abbreviate
\begin{align*}
  (P^{\alpha}\mu)_{z} \coloneqq \int_{0}^{1} k_{\alpha} p_{\alpha}(t, z)(\tau_{(1-t)z})_{*}(\mu_{ts_{\alpha}z})\ dt \in M^{+}_{b}(K).
\end{align*}
The same arguments as for $Q$ show that the operators $P^{\alpha}\colon \wt X\to \wt X$ are well-defined.
Given a word $\beta=\beta_{1}\cdots \beta_{j}$ consisting of roots $\beta_{i}\in R_{+}$, we define
\begin{align*}
  P^{\beta} = P^{\beta_{1}}\circ\ldots\circ P^{\beta_{j}}.
\end{align*}

\begin{lemma}
  There is a finite sequence of roots $\beta_{1},\ldots, \beta_{m}\in R_{+}$ such that if we define
  \begin{align*}
    w_{0}\coloneqq \id, \quad w_{j}=s_{\beta_{j}}\cdots s_{\beta_{1}}\in W\ (1\leq j\leq m), 
  \end{align*}
  then $A_{z}=\operatorname{aff}(\{w_{j}z : 0\leq j\leq m-1\})$ for all $z\in K$.
\end{lemma}
\begin{proof}
  This is a direct consequence of the main theorem in \cite{csw}, as they show that one can actually build the whole reflection group $W$ from a certain sequence $w_{j}$ of this form consisting even of simple root reflections.
\end{proof}

We now fix such a sequence and study the operator
\begin{align*}
  P\coloneqq P^{\beta_{1}\ldots \beta_{m}}\colon\wt X\to \wt X.
\end{align*}

\begin{proposition}\label{prop:Psmoothing}
  For every $\mu\in\wt X$ we have
  \begin{align*}
    (P\mu)_{z} \ll \lambda_{A_{z}}
  \end{align*}
  for all $z\in K$.
\end{proposition}
\begin{proof}
  Let $t=(t_{1}, \ldots, t_{m})\in (0,1)^{m}$ and $v_{j}=w_{j}z$.
  We define
  \begin{align*}
    y_{0}=z,\quad y_{j}(t)=t_{j}s_{\beta_{j}}y_{j-1}(t) 
  \end{align*}
  and
  \begin{align}\label{eqn:defPhi}
    \phi_{z}(t) = \sum_{j=0}^{m-1} (1-t_{j+1})y_{j}(t).
  \end{align}
  For an arbitrary $\mu\in\wt X$ we calculate by induction
  \begin{align}\label{eqn:Pformula}
    (P\mu)_{z} = \int_{(0, 1)^{m}} \big(\tau_{\phi_{z}(t)}\big)_{*}(\mu_{y_{m}(t)})\ dg_{z}(t) 
  \end{align}
  with 
  \begin{align}\label{eqn:defgz}
    g_{z}(t) \coloneqq  \prod_{j=1}^{m} k_{\beta_{j}}p_{\beta_{j}}(t_{j}, y_{j-1}(t)).
  \end{align}
  Consider the $C^{\infty}$-diffeomorphism
  \begin{align*}
    \Phi\colon (0, 1)^{m}\to\Delta_{m} = \Big\{u\in\R^{m} : u_{j}>0, \sum_{j=0}^{m-1}u_{j}<1\Big\},\ t=(t_{1}, \ldots, t_{m})\mapsto u=(u_{0}, \ldots, u_{m-1})
  \end{align*}
  with
  \begin{align*}
    u_{j} = t_{1}\cdots t_{j}(1-t_{j+1}) \qquad (0\leq j\leq m-1).
  \end{align*}
  In these coordinates \cref{eqn:defPhi} turns into the linear map
  \begin{align*}
    L_{z}(u)=\phi_{z}(t) = \sum_{j=0}^{m-1} u_{j} v_{j}
  \end{align*}
  and furthermore
  \begin{align*}
    y_{m}(t) = q_{m}(u)\coloneqq \left(1-\sum_{j=0}^{m-1}u_{j}\right) v_{m}. 
  \end{align*}
  Now we claim that the linear map
  \begin{align*}
    \Psi\colon \R^{m} \to \R\times A_{z},\ u \mapsto \left(\sum_{j=0}^{m-1}u_{j},\ \sum_{j=0}^{m-1}u_{j}v_{j}\right)
  \end{align*}
  is surjective. Indeed, note that $y=\sum_{j=0}^{m-1}\frac{1}{m}v_{j}$ is $W$-invariant, thus $y=0$. Hence, $(1, 0)\in\operatorname{im} \Psi$. Since $A_{z}=\operatorname{aff}(\{v_{0}, \ldots, v_{m-1}\})$ and $\Psi$ is clearly linear, we thus conclude that $\Psi$ is surjective.
  The push-forward measure $\Phi_{*}(dg_{z})$ is absolutely continuous with respect to the Lebesgue measure on $\Delta_{m}\subseteq\R^{m}$ since $g_{z}$ is a density and $\Phi$ is a $C^{\infty}$-diffeomorphism. 
  Furthermore, since $\Psi$ is a linear surjection, push-forward by $\Psi$ turns absolutely continuous measures with respect to the Lebesgue measure on $\R^{m}$ into absolutely continuous measures with respect to the Lebesgue measure on $\R\times A_{z}$. In fact, this is immediate by choosing bases and using Fubini.
  Thus there is a density function $h_{z}$ such that
  \begin{align*}
    (P\mu)_{z} &= \int_{(0, 1)^{m}}\big(\tau_{\phi_{z}(t)}\big)_{*}(\mu_{y_{m}(t)})\ dg_{z}(t)\\ 
               &=\int_{\Delta_{m}} \big(\tau_{L_{z}(u)}\big)_{*}(\mu_{q_{m}(u)})\ d\Phi_{*}(dg_{z})(u)\\
               &=\int_{0}^{1}\int_{K} (\tau_{\xi})_{*}(\mu_{(1-r)v_{m}})\, h_{z}(r, \xi)\ d\lambda_{A_{z}}(\xi)\, dr.
  \end{align*}
  Indeed, $h_{z}\,dr\otimes d\lambda_{A_{z}}=(\Psi\circ\Phi)_{*}(dg_{z})$ and the image of $(0, 1)^{m}$ under $\Psi\circ\Phi$ is contained in $(0,1)\times K$.
  Now if $B\subseteq K$ is measurable with $\lambda_{A_{z}}(B\cap A_{z})=0$ then
  \begin{align*}
    (P\mu)_{z}(B)=\int_{0}^{1}\int_{K}\int_{K} \mathbbm{1}_{B}(\zeta+\xi)\, h_{z}(r,\xi)\, d\lambda_{A_{z}}(\xi)\,d\mu_{(1-r)v_{m}}(\zeta)\, dr = 0
  \end{align*}
  by Fubini-Tonelli.
\end{proof}

Expanding $Q^{m}$ recursively shows that
\begin{align*}
  Q^{m} = \sum_{(\alpha_{j})_{1\leq j \leq m}\in R_{+}^{m}} P^{\alpha_{1}\ldots \alpha_{m}}.
\end{align*}
Thus
\begin{align*}
  (Q^{m}\mu)_{z} = (P\mu)_{z}+(R\mu)_{z} 
\end{align*}
with some remainder term $R\colon \wt X\to \wt X$.

\begin{lemma}\label{lem:massLoweringR}
  Suppose $k>0$. Let $M>0$ and consider the subset
  \begin{align*}
    \wt X_{M} =  \{\mu \in \wt X : \mu_{z}(K)\leq M \ (\forall z\in K)\}.
  \end{align*}
Then there is a constant $0<c\leq 1$ such that for all $\mu\in\wt X_{M}$ we have
  \begin{align*}
    (R\mu)_{z}(K) \leq (1-c)M
  \end{align*}
  for all $z\in K$. In other words, $R$ maps $\wt X_{M}\to \wt X_{(1-c)M}$.
\end{lemma}
\begin{proof}
  For a word $\beta=\beta_{1}\ldots\beta_{j}$ let $g_{z}^{\beta}$ be analogously defined as in \cref{eqn:defgz}. Since $Q^{m}=\sum_{\gamma}P^{\gamma}$ with $\gamma=(\gamma_{j})_{1\leq j\leq m}\in R_{+}^{m}$, we have
  \begin{align*}
    R=\sum_{\gamma\neq \beta} P^{\gamma}, 
  \end{align*}
  where $\beta$ is the word used to define $P$.
  From the lower bound from \cref{ineq:growthPalpha} we see that
  \begin{align*}
    c\coloneqq \inf_{z\in K} \int_{(0, 1)^{m}}g_{z}^{\beta}(t)\ dt > 0.
  \end{align*}
  By \cref{eqn:mass1} we have
  \begin{align*}
    \int_{(0, 1)^{m}} \sum_{\gamma} g_{z}^{\gamma}(t)\ dt = 1.
  \end{align*}
  Thus for $\mu\in\wt X_{M}$ we have (using the analogue of \cref{eqn:Pformula})
  \begin{align*}
    (R\mu)_{z}(K) &\leq M\int_{(0, 1)^{m}} \sum_{\gamma\neq \beta} g_{z}^{\gamma}(t)\ dt \leq (1-c)M.
  \end{align*}
\end{proof}

\begin{lemma}\label{lem:lebesgueDecompMeasurable}
  Let $\mu\in\wt X$ and denote for a measure $\mu_{z}$ its Lebesgue decomposition with respect to $\lambda_{A_{z}}$ by $\mu_{z}=\mu_{z}^{\operatorname{ac}}+\mu_{z}^{\operatorname s}$. Then the families $\mu^{\operatorname{ac}}\coloneqq (\mu_{z}^{\operatorname{ac}})_{z\in K}$ and $\mu^{\operatorname{s}}\coloneqq (\mu_{z}^{\operatorname{s}})_{z\in K}$ also belong to $\wt X$. 
\end{lemma}
\begin{proof}
  Since $\mu_{z}^{\operatorname{ac}}\leq \mu_{z}$ and also $\mu_{z}^{\operatorname{s}}\leq \mu_{z}$ the support and total mass conditions are obvious. Thus we only need to check the measurability of the mappings
  \begin{align*}
    z\mapsto \mu_{z}^{\operatorname{ac}}\quad\text{and}\quad z\mapsto \mu_{z}^{\operatorname{s}}. 
  \end{align*}
  We claim that for fixed measurable $B\subseteq K$ the function
  \begin{align*}
    K\ni z\mapsto \lambda_{A_{z}}(B\cap A_{z}) \in [0, \infty)
  \end{align*}
  is measurable. Since $A_{z}=\spann C(z)$, there are actually only finitely many different subspaces $A_{z}, z\in K$ and thus only finitely many different measures $\lambda_{A_{z}}$.
  Indeed, if $R$ is irreducible then $A_{z}=\spann C(z)$ is either $\{0\}$ or $\a$ depending on whether $z=0$ or $z\neq 0$. Thus
  \begin{align*}
    \lambda_{A_{z}} = \mathbbm{1}_{\{z\neq 0\}} \lambda_{\a} + \mathbbm{1}_{\{z=0\}}\delta_{0},
  \end{align*}
  which shows that $\lambda_{A_{z}}(B\cap A_{z})$ depends measurably on $z$. This shows that $z\mapsto \lambda_{A_{z}}(\cdot\cap A_{z})$ defines a kernel in the sense of \cite[p. 29]{kallenberg}.
  For general $R$, decomposing $R=R^{1}\sqcup\ldots\sqcup R^{d}$ into irreducible subsystems decomposes $W=W^{1}\times \cdots \times W^{d}$ on $\a = \bigoplus_{i=1}^{d} \a_{i}$ with $\a_{i}=\spann\{\alpha^{\vee} :\alpha\in R^{i}\}$. Then $\lambda_{A_{z}}$ becomes a product measure, and thus $z\mapsto \lambda_{A_{z}}(B\cap A_{z})$ measurable by \cite[Lem. 1.17]{kallenberg}.
  Thus the mappings $z\mapsto \mu_{z}$ and $z\mapsto \lambda_{A_{z}}(\cdot\cap A_{z})$ define kernels in the sense of the definition \cite[p. 29]{kallenberg}. Hence by the Lebesgue decomposition theorem for kernels (\cite[Thm. 1.28, Cor. 1.29]{kallenberg}) the mappings $z\mapsto\mu_{z}^{\operatorname{ac}}$ and $z\mapsto\mu_{z}^{\operatorname{s}}$ are measurable.
\end{proof}

We are now able to prove
\begin{theorem}\label{thm:abscont}
  For all $x\in\a$ and $k>0$ we have $\pi_{k, x}\ll \lambda_{A_{x}}$.
\end{theorem}
\begin{proof}
  Since $X\subseteq\wt X$, $\pi_{k}=(\pi_{k, z})_{z\in K}$ is still a fixed point of $Q\colon\wt X\to\wt X$. Furthermore,
  \begin{align*}
    Q^{m} = P + R
  \end{align*}
  with some remainder term $R\colon\wt X\to \wt X$. Consider the Lebesgue decomposition $\pi_{k, z}=\pi_{k, z}^{\operatorname{ac}}+\pi_{k, z}^{\operatorname{s}}$ into absolutely continuous and singular parts.
  We denote $\pi_{k}^{\operatorname{ac}}=(\pi_{k, z}^{\operatorname{ac}})_{z\in K}$ and $\pi_{k}^{\operatorname{s}}=(\pi_{k, z}^{\operatorname{s}})_{z\in K}$.
  Using the fixed-point property we thus see
  \begin{align}\label{eqn:QmApplied}
    \pi_{k}^{\operatorname{ac}}+\pi_{k}^{\operatorname{s}}=\pi_{k} = Q^{m}\pi_{k} = Q^{m}\pi_{k}^{\operatorname{ac}} + P\pi_{k}^{\operatorname{s}} + R\pi^{\operatorname{s}}_{k}.
  \end{align}
  Note that $\pi_{k}^{\operatorname{ac}}, \pi_{k}^{\operatorname{s}}\in\wt X$ by \cref{lem:lebesgueDecompMeasurable}.
  By \cref{lem:preservingAbsCont} we see that $(Q^{m}\pi_{k}^{\operatorname{ac}})_{z}$ is absolutely continuous. By \cref{prop:Psmoothing} we see that $(P\pi_{k}^{\operatorname{s}})_{z}$ is absolutely continuous. 
  Lastly, defining $S=\sup_{z\in K}\pi^{\operatorname{s}}_{k, z}(K)$ we have $\pi_{k}^{\operatorname{s}}\in \wt X_{S}$ and thus by \cref{eqn:QmApplied} and \cref{lem:massLoweringR}
  \begin{align*}
    \pi_{k, z}^{\operatorname{s}}(K)\leq (R\pi_{k}^{\operatorname{s}})_{z}(K) \leq (1-c)S.
  \end{align*}
  Thus $S\leq (1-c)S$ which implies $S=0$. Thus $\pi_{k, z}^{\operatorname{s}}=0$ for all $z\in K$ and hence $\pi_{k, z}=\pi_{k, z}^{\operatorname{ac}}$.
\end{proof}

\section*{Acknowledgements}
We would like to thank Margit Rösler for valuable discussions and for suggesting to investigate whether the existence of representing measures can be ensured by means of a fixed-point argument. 
\fundingThanks

\section*{Declaration on the use of AI tools}
This paper transfers methods from the forthcoming paper \cite{lor}, where the
corresponding results for the Dunkl kernel are obtained by substantial
assistance from ChatGPT Astra 6.1 and Claude Opus 5.5. 
The adaptation to the present setting was carried out by the author.
During this work, Claude Opus 5.5 was used to check proofs, discuss alternative arguments and suggest simplifications. 
The manuscript was written by the author. He has verified all arguments and takes full
responsibility for the content of this paper.

\bibliography{literature} 
\bibliographystyle{alpha}%ieeetr

\end{document}